\documentclass[11pt,reqno]{amsart}
\usepackage{amsmath,amssymb,amsfonts,amsthm,mathtools}
\usepackage{enumitem}
\usepackage{hyperref}
\usepackage{geometry}
\usepackage{lmodern}
\usepackage{microtype}
\usepackage{cite}
\newtheorem{theorem}{Theorem}[section]
\newtheorem{proposition}[theorem]{Proposition}
\newtheorem{lemma}[theorem]{Lemma}
\newtheorem{corollary}[theorem]{Corollary}
\newtheorem{remark}[theorem]{Remark}
\theoremstyle{definition}
\newtheorem{definition}[theorem]{Definition}
\newtheorem{example}[theorem]{Example}

\newcommand{\D}{\mathbb D}

\newcommand{\T}{\mathbb T}

\hypersetup{hidelinks,pdftitle={Universal Composite Toeplitz Operators on H1},pdfauthor={Sanjay Kumar}}
\newcommand{\LL}{L\log L}
\newcommand{\U}{\mathcal U}
\newcommand{\W}{\mathcal W}
\newcommand{\J}{J_\alpha}
\newcommand{\ind}{\mathbf 1}
\allowdisplaybreaks[2]
\newcommand{\BMOA}{\mathrm{BMOA}}
\newcommand{\Pcal}{\mathcal P}

\newcommand{\dm}{\,dm}

\title[Composite Toeplitz operators on $H^1$]{ Composite Toeplitz Operators on $H^1$}
\author{Sanjay Kumar}
\address{Department of Mathematics, Central University of Jammu, Jammu, India}
\email{sanjay.math@cujammu.ac.in, sanjaykmath@gmail.com}
\date{\today}
\begin{document}
\begin{abstract}
For a fixed analytic self-map $\alpha$ of the unit disc, we ask when
$P(\varphi(f\circ\alpha)^*)$ extends from polynomials to a bounded operator on $H^1$ for every
$\varphi\in L^\infty(\T)$. We prove that this holds precisely when the
boundary pullback measure satisfies
$\mu_\alpha(S(I))=O(|I|/\log(e/|I|))$ uniformly over arcs.
We obtain equivalent tests using normalized kernels and the composition
embedding into $L\log L$. Weighted pullback measures give two-sided
bounds for the uniform operator norm. We also show that a single
unimodular symbol detects the essential norm of the embedding up to
absolute factors. For a family of logarithmic perturbations we compute
the leading term of the maximal window mass and identify the transition from
unboundedness to boundedness and then to compactness.
\end{abstract}
\maketitle
\setlength{\abovedisplayskip}{5pt plus 1pt minus 1pt}
\setlength{\belowdisplayskip}{5pt plus 1pt minus 1pt}
\setlength{\abovedisplayshortskip}{1pt}
\setlength{\belowdisplayshortskip}{3pt}
\setlist{nosep,topsep=3pt}
\setlength{\jot}{2pt}
\setlength{\medskipamount}{4pt plus 1pt minus 1pt}
\setlength{\smallskipamount}{2pt plus 1pt minus 1pt}
\section{Introduction}

Write $\D$ for the open unit disc and $\T$ for its boundary. Write $f^*$ for radial boundary values. Let $\alpha:\D\to\D$ be analytic and let
$\varphi\in L^\infty(\T)$. We study
\begin{equation}\label{eq:def}
  \mathcal T_{\varphi,\alpha}f
       =P\big(\varphi\,(f\circ\alpha)^*\big),
       \qquad f\in\Pcal,
\end{equation}
where $\Pcal$ denotes the analytic polynomials and $P$ is the Riesz
projection onto nonnegative Fourier modes, interpreted on $L^2(\T)$.

For $1<p<\infty$, the Riesz projection is bounded on $L^p(\T)$, and
Littlewood's subordination principle~\cite{Littlewood,Shapiro} gives boundedness of $C_\alpha$ on
$H^p$. Thus the factorization
\[
  \mathcal T_{\varphi,\alpha}=T_\varphi C_\alpha
\]
immediately yields boundedness on $H^p$ for every
$\varphi\in L^\infty(\T)$. At $p=1$, the Riesz projection is not bounded
from $L^1$ to $H^1$, and this direct argument breaks down.

For $\alpha(z)=z$, the problem reduces to boundedness of a Toeplitz
operator on $H^1$. Papadimitrakis and Virtanen \cite{PV} studied this
question for individual symbols. See also \cite{Nikolski} for background
on the projection and factorization. Here we fix $\alpha$ and require
boundedness for every $\varphi\in L^\infty$. The closed graph theorem
then gives a uniform estimate on the symbol unit ball. In testing that
estimate we may choose the phase of $\varphi$ to depend on both a
polynomial and a dual vector.

Rochberg~\cite{Rochberg} studied the boundedness of projected
composition operators $K_\psi f=P(f\circ\psi)$ on $H^2$ for general
boundary maps $\psi$. When $\psi=\alpha^*$, the projection leaves
$f\circ\alpha^*$ unchanged for every analytic polynomial $f$.
In \eqref{eq:def}, multiplication by $\varphi$ can introduce negative
Fourier modes even for such $f$. This is where the projection enters
the boundedness problem on $H^1$.

Weighted composition operators $f\mapsto h(f\circ\alpha)$ with
analytic $h$ provide a related setting. Contreras and
Hern\'andez-D\'iaz \cite{CHD} studied such operators between Hardy
spaces. Gallardo-Guti\'errez, Kumar and Partington \cite{GKP}
used pullback measures and kernel tests on $H^2$. In our problem
the projection follows multiplication by a measurable symbol.
The positive measures that enter the proof arise from dual vectors
$g\in\BMOA$ and have boundary densities $|g^*|$ before taking the
pushforward under $\alpha^*$.

Composition embeddings into Orlicz spaces have a separate history.
Lef\`evre, Li, Queff\'elec and Rodr\'iguez-Piazza
\cite[Theorems 4.10 and 4.11]{LLQRP-HO} established window and
scale-envelope tests for continuous and compact Hardy--Orlicz
embeddings. Their results apply to the embedding in this paper after
inner--outer factorization and a change of Young functions. We give
the reduction in Section~\ref{sec:prior}. The issue for the projected family is to
pass from these embedding criteria to estimates uniform in the symbol.
We do this for every measurable restriction of the boundary map,
with constants independent of the restricting set. This uniformity
allows us to localize the essential norm near the circle.

Let $m$ be normalized arc length and $\alpha^*$ the radial boundary function of $\alpha$. For Borel $E\subseteq\overline\D$ put
\[
 \mu_\alpha(E)=m\{\zeta:\alpha^*(\zeta)\in E\},\qquad
 S(I)=\{r\xi:\xi\in I,\ 1-|I|\le r\le1\}.
\]
We take closed arcs of positive normalized length $|I|=m(I)$,
including $\T$. Write $\omega(s)=s\log(e/s)$ for $0<s\le1$ and
$\omega(0)=0$. Define
\[
 \W(\mu)=\sup_I\frac{\omega(\mu(S(I)))}{|I|},\qquad
 F_w(z)=\frac{1-|w|^2}{(1-\overline w z)^2}\quad(w\in\D).
\]
The first expression is used for positive measures of mass at most one.
The modulus of $F_w$ on $\T$ is the Poisson kernel, so that
$\|F_w\|_{H^1}=1$.

\begin{theorem}\label{thm:summary}
Let $\alpha:\D\to\D$ be analytic. The following assertions are equivalent.
\begin{enumerate}[label=(\roman*)]
\item For every $\varphi\in L^\infty$, $\mathcal T_{\varphi,\alpha}$
extends boundedly to $H^1$.
\item $\J f=(f\circ\alpha)^*$ defines a bounded operator from $H^1$
to $\LL(m)$.
\item The normalized kernels satisfy
\[
 \sup_{w\in\D}\sup_{\|g\|_{\BMOA}\le1}
 \int_\T |F_w(\alpha^*)|\,|g^*|\,dm<\infty .
\]
\item There is a constant $C$ such that
\begin{equation}\label{eq:logwindow}
 \mu_\alpha(S(I))\le C\,\frac{|I|}{\log(e/|I|)}
 \quad\text{for all arcs }I .
\end{equation}
\end{enumerate}
If these conditions hold, then
\begin{equation}\label{eq:quant}
 \U(\alpha):=\sup_{\|\varphi\|_\infty\le1}
 \|\mathcal T_{\varphi,\alpha}\|_{H^1\to H^1}
 \asymp\|\J\|_{H^1\to\LL(m)}\asymp\W(\mu_\alpha).
\end{equation}
The comparison constants are absolute. Moreover, under these
conditions every $\mathcal T_{\varphi,\alpha}$ is compact if and
only if the bound in \eqref{eq:logwindow} holds with little-$o$
in place of big-$O$ as $|I|\downarrow0$, uniformly in the arc.
\end{theorem}

The essential norm estimate makes the role of the symbol more precise.
Write $\rho_{\mu_\alpha}(h)=\sup_{|I|=h}\mu_\alpha(S(I))$ and let
$\|\cdot\|_e$ denote distance to the compact operators. Under the
equivalent conditions of Theorem~\ref{thm:summary},
Theorems~\ref{thm:ess} and~\ref{thm:allcompact} give
\[
 \sup_{|\varphi|=1\ {\rm a.e.}}\|\mathcal T_{\varphi,\alpha}\|_e
 \asymp \|\J\|_e
 \asymp \limsup_{h\downarrow0}
 \frac{\rho_{\mu_\alpha}(h)}{h}\log\frac{e}{h}.
\]
For the norm estimate in \eqref{eq:quant} we can choose a different
phase for each pair of test functions. For the essential norm lower
bound we construct one unimodular symbol that works along an entire
sequence of shrinking windows. At the critical parameter in
Corollary~\ref{cor:two-symbols}, this symbol gives a noncompact
operator although the constant symbol $1$ gives a compact operator.

In Section~\ref{sec:testing} we pass from symbols to dual vectors.
Section~\ref{sec:associate} identifies the resulting function space.
Section~\ref{sec:windows} proves Theorem~\ref{thm:summary}, and
Section~\ref{sec:compact} compares the essential norm of $\J$ with the supremum
of the essential norms of the projected operators. The lower estimate
requires one symbol that works along an entire sequence of kernels.
Sections~\ref{sec:examples} and~\ref{sec:critical} examine boundary
contact, including the borderline case of \eqref{eq:logwindow}.

\section{Preliminaries}\label{sec:preliminaries}

We use normalized Lebesgue measure $m$ on $\T$. The Hardy space
$H^1(\D)$ is equipped with its usual norm
\[
 \|f\|_{H^1}=\sup_{0<r<1}\int_\T |f(r\zeta)|\dm(\zeta).
\]
For $f\in H^1$, its radial boundary function is denoted by $f^*$.
The analytic projection $P$ is the orthogonal projection from
$L^2(\T)$ onto $H^2(\D)$, viewed through boundary values.

For $\varphi\in L^\infty(\T)$ and a polynomial $f$, the function
$f\circ\alpha$ belongs to $H^\infty$, so
$\varphi(f\circ\alpha)^*\in L^2(\T)$. Thus \eqref{eq:def} is well-defined
and belongs to $H^2\subset H^1$.

We write $C_\alpha f=f\circ\alpha$, $\J f=(C_\alpha f)^*$ and
$T_\varphi u=P(\varphi u)$ when defined.
Radial limits, polynomial density and inner--outer factorization
are understood as in \cite{Duren}. Littlewood's theorem gives
\[
 \|C_\alpha f\|_{H^1}\le
 \frac{1+|\alpha(0)|}{1-|\alpha(0)|}\|f\|_{H^1}.
\]
Indeed, the Poisson integral of $|f^*|$ majorizes $|f|$.
Its composition with $\alpha$ is harmonic, and its value at zero is
bounded by the right side. We always use $(f\circ\alpha)^*$ for
general $f$ until $\mu_\alpha(\T)=0$ has been established. This avoids
evaluating an arbitrary boundary representative on a contact set.

We use the analytic form of $H^1$--BMO duality
\cite{FS,Garnett}. See also Girela~\cite[Sections~5 and~7]{Girela}. The space $\BMOA$ consists of $g\in H^2$
whose boundary functions have bounded mean oscillation. We use the
dual norm given by the pairing
\begin{equation}\label{eq:pair}
 \langle F,g\rangle=\lim_{r\uparrow1}
 \int_\T F(r\zeta)\overline{g^*(\zeta)}\,dm(\zeta).
\end{equation}
The limit represents the continuous functional because dilates converge
in $H^1$. For $F\in H^2$ it equals the ordinary boundary integral by
Cauchy--Schwarz. Absolute integrability of $F^*g^*$ for general
$F\in H^1$ is never required. The dual norm is equivalent to
\[
 |g(0)|+\sup_I\frac1{|I|}\int_I|g^*-(g^*)_I|\,dm,
 \qquad u_I=|I|^{-1}\int_I u\,dm .
\]
In particular, John--Nirenberg \cite{JN} gives absolute $a>0$ and
$B\ge1$ such that
\begin{equation}\label{eq:exp}
 \int_\T e^{a|g^*|}\,dm\le B\qquad(\|g\|_{\BMOA}\le1).
\end{equation}
For complex functions one applies the real inequality to both
components, uses the bound on $g(0)$ and decreases $a$ if needed.

Throughout, $\Phi(t)=t\log(e+t)$ for $t\ge0$. On a finite measure
space with measure $\sigma$ we write $\LL(\sigma)=L^\Phi(\sigma)$,
equipped with the Luxemburg norm
\[
 \|u\|_{\Phi,\sigma}=\inf\{\lambda>0:
      \int\Phi(|u|/\lambda)\,d\sigma\le1\}.
\]
On the circle we omit $m$ from the subscript. The complementary
space is $\exp L$ up to equivalent norms on a probability space
\cite{RaoRen}. We write $X\lesssim Y$ if $X\le CY$ for an absolute
constant, allowing dependence on fixed parameters in examples.
\begin{definition}
An analytic self-map $\alpha:\D\to\D$ is said to have the
\emph{universal-symbol property} if, for every
$\varphi\in L^\infty(\T)$, the operator
$\mathcal T_{\varphi,\alpha}$ initially defined on $\Pcal$ has a
bounded extension to $H^1(\D)$.
\end{definition}
\section{BMOA testing characterization}
\label{sec:testing}
\begin{lemma}\label{lem:testing}
Let $\alpha:\D\to\D$ be analytic, let $f\in\Pcal$, and put
$h=f\circ\alpha$. With the dual norm on $\BMOA$ fixed in
Section~\ref{sec:preliminaries}, we have
\begin{equation}\label{eq:fixedf}
 \sup_{\|\varphi\|_\infty\leq 1}
 \big\|P(\varphi h^*)\big\|_{H^1}
 =
 \sup_{\|g\|_{\BMOA}\leq 1}
 \int_\T |h^*(\zeta)|\,|g^*(\zeta)|\dm(\zeta).
\end{equation}
With the equivalent norm given by $|g(0)|$ plus the mean oscillation
seminorm, the two sides are comparable.
\end{lemma}

\begin{proof}
Since $\varphi h^*\in L^2$ and $g\in H^2$, orthogonality and the
dual norm give
\[
 \|P(\varphi h^*)\|_{H^1}
 =\sup_{\|g\|_{\BMOA}\le1}
 \left|\int_\T\varphi h^*\overline{g^*}\,dm\right|.
\]
Interchange the two suprema. For fixed $g$ choose
$\varphi=\overline q/|q|$ on $\{q\ne0\}$ and zero elsewhere, where
$q=h^*\overline{g^*}$. This attains the upper bound $\int_\T |q|\,dm$.
\end{proof}

\begin{theorem}\label{thm:main}
Let $\alpha:\D\to\D$ be analytic. The following are equivalent.

\begin{enumerate}[label=(\roman*)]
\item $\alpha$ has the universal-symbol property.
\item There is a constant $M_\alpha<\infty$ such that
\begin{equation}\label{eq:BMOAcriterion}
 \sup_{\substack{f\in\Pcal\\\|f\|_{H^1}\leq1}}
 \ \sup_{\substack{g\in\BMOA\\\|g\|_{\BMOA}\leq1}}
 \int_\T |f(\alpha^*(\zeta))|\,|g^*(\zeta)|\dm(\zeta)
 \leq M_\alpha.
\end{equation}
\end{enumerate}
Moreover, if these conditions hold, then the map
\[
 \mathcal S_\alpha:L^\infty(\T)\to\mathcal B(H^1),
 \qquad \mathcal S_\alpha(\varphi)=\mathcal T_{\varphi,\alpha},
\]
is bounded. For the least admissible $M_\alpha$ in \eqref{eq:BMOAcriterion},
\begin{equation}\label{eq:uniform}
 \|\mathcal S_\alpha\|=\sup_{\|\varphi\|_\infty\le1}
 \|\mathcal T_{\varphi,\alpha}\|_{H^1\to H^1}=M_\alpha .
\end{equation}
\end{theorem}

\begin{proof}
Assume (ii). By Lemma~\ref{lem:testing}, for every polynomial $f$ and
every $\varphi\in L^\infty$,
\[
 \|\mathcal T_{\varphi,\alpha}f\|_{H^1}
 \leq M_\alpha\|\varphi\|_\infty\|f\|_{H^1}.
\]
Since $\Pcal$ is dense in $H^1$, the operator has a unique bounded
extension, proving (i) and $\|\mathcal S_\alpha\|\le M_\alpha$.

Conversely, assume (i). Define $\mathcal S_\alpha$ as above. We first
show that its graph is closed. Suppose
$\varphi_j\to\varphi$ in $L^\infty$ and
$\mathcal S_\alpha(\varphi_j)\to A$ in operator norm. For each
$f\in\Pcal$, put $h=f\circ\alpha\in H^\infty$. Since $P:L^2\to H^2$
is contractive and $\|u\|_{H^1}\leq\|u\|_{H^2}$,
\[
 \begin{split}
 \|P((\varphi_j-\varphi)h^*)\|_{H^1}
 &\leq \|P((\varphi_j-\varphi)h^*)\|_{H^2}\\
 &\leq \|\varphi_j-\varphi\|_\infty\|h\|_{H^2}
 \longrightarrow0.
 \end{split}
\]
It follows that $Af=P(\varphi h^*)$ on $\Pcal$. By uniqueness of
bounded extensions, $A=\mathcal S_\alpha(\varphi)$. Thus the graph is
closed. The closed graph theorem implies that
$\mathcal S_\alpha:L^\infty\to\mathcal B(H^1)$ is bounded.
By density, each operator norm can be computed on the polynomial
unit ball. Taking the supremum in Lemma~\ref{lem:testing} over that
ball shows that the left side of \eqref{eq:BMOAcriterion} equals
$\|\mathcal S_\alpha\|$. This proves (ii) and \eqref{eq:uniform}.
\end{proof}

\section{The associate space of BMOA}\label{sec:associate}
For a fixed polynomial $f$, the dual test depends only on
$|f(\alpha^*)|$. We first compute the corresponding norm for arbitrary
measurable functions. This separates a fact about boundary function
spaces from the geometry of $\alpha$.
\begin{definition}
For a measurable function $u$ on $\T$, set
\begin{equation}\label{eq:bmoa-associate-norm}
 \|u\|_{X_{\BMOA}}
 :=\sup_{\substack{g\in\BMOA\\
                    \|g\|_{\BMOA}\leq1}}
       \int_{\T}|u(\zeta)|\,|g^*(\zeta)|\,dm(\zeta),
\end{equation}
and let $X_{\BMOA}$ consist of those $u$ for which this quantity is finite. The norm on $\BMOA$ is the dual norm of Section~\ref{sec:preliminaries}.
\end{definition}
Here the associate space is defined by absolute boundary testing.
Its elements are measurable functions, whereas the Banach dual of
$\BMOA$ consists of continuous linear functionals on $\BMOA$.

\begin{theorem}
\label{thm:X-is-LlogL}
On the unit circle,
\[
                  X_{\BMOA}=L\log L
\]
with equivalent norms. More precisely, for every measurable $u$,
\begin{equation}\label{eq:X-LlogL-equivalence}
 c\,\|u\|_{L\log L}
 \leq \|u\|_{X_{\BMOA}}
 \leq C\,\|u\|_{L\log L},
\end{equation}
where the constants are independent of $u$.

For $0<A=\|u\|_1<\infty$ an equivalent homogeneous functional is
\[
 B(u)=\int_\T |u|\log(e+|u|/A)\,dm .
\]
\end{theorem}
\begin{proof}
Write $v=|u|$. Testing with $g=1$ settles $A=\infty$, since
$\Phi(t)\ge t$. The zero function is immediate. Suppose $0<A<\infty$.
If $B(u)<\infty$, then $B(u)\ge A$ and
$\int\Phi(v/B(u))\,dm\le1$. Conversely, if
$\int\Phi(v/\lambda)\,dm\le1$, then $A\le\lambda$ and
\[
 B(u)\le \int v\log(e+v/\lambda)\,dm+A\log(\lambda/A)
 \le(1+1/e)\lambda .
\]
This proves the norm comparison, including the case of infinite values.

\smallskip
\noindent\emph{Upper estimate.}
The John--Nirenberg inequality gives the continuous embedding
$\BMOA\hookrightarrow\exp L$ on $\T$. Since $L\log L$ and $\exp L$
are complementary Orlicz spaces, Orlicz--H\"older yields
\[
 \int_{\T}v|g^*|\,dm
 \leq C\|v\|_{L\log L}\|g\|_{\BMOA}.
\]
Taking the supremum over the BMOA unit ball proves the upper estimate.

\smallskip
\noindent\emph{Lower estimate.}
Let $M$ be the uncentred Hardy--Littlewood maximal operator on the
circle, with the whole circle allowed among the arcs in the defining
supremum. Then $Mv\geq A$ almost everywhere. Define
\[
                    h=\log\frac{Mv}{A}.
\]
The Coifman--Rochberg theorem implies
\[
                    \|h\|_{\mathrm{BMO}}\leq C_1,
\]
where the norm denotes the BMO seminorm \cite{CoifmanRochberg}. Moreover, the weak $(1,1)$ estimate
for $M$ gives, for $s>0$,
\[
 m\{h>s\}
 =m\{Mv>Ae^s\}\leq C_2e^{-s}.
\]
By the layer-cake formula,
\[
 0\leq\int_{\T}h\,dm
 =\int_0^\infty m\{h>s\}\,ds\leq C_3.
\]
Thus the full BMO norm of $h$ is bounded by an absolute constant.

For completeness, the circle version of \cite{CoifmanRochberg}
follows by extending $v$ periodically to the line. Averages on
intervals longer than a period are at most $2A$. Thus the line
maximal function lies between $Mv$ and $2Mv$, and the logarithms
differ by a bounded function. Restricting the BMO estimate to
intervals of length at most one gives the stated circle estimate.

Let $G$ have real part equal to the Poisson extension of $h$ and
$\operatorname{Im}G(0)=0$. Boundedness of harmonic conjugation on BMO
\cite{Garnett} gives $\|G\|_{\BMOA}\lesssim1$. In particular,
$|G^*|\geq h$ almost everywhere. Rescaling $G$ if necessary in the
definition of $X_{\BMOA}$, we obtain
\[
 \|u\|_{X_{\BMOA}}
 \geq c_1\int_{\T}v h\,dm.
\]
Since $Mv\geq v$ almost everywhere and $h\geq0$,
\[
 \int_{\T}v h\,dm
 \geq \int_{\T}v\log^+\!\left(\frac{v}{A}\right)dm.
\]
On the other hand, the constant function $1$ belongs to BMOA, so
$\|u\|_{X_{\BMOA}}\geq c_2 A$. Finally,
\[
 A+\int_{\T}v\log\!\left(e+\frac{v}{A}\right)dm
 \asymp A+\int_{\T}v\log^+\!\left(\frac{v}{A}\right)dm.
\]
Combining these estimates proves the lower inequality in
\eqref{eq:X-LlogL-equivalence}.
\end{proof}
\begin{theorem}
\label{thm:exact-LlogL}
An analytic self-map $\alpha$ has the universal-symbol property if
and only if the composition operator initially defined on analytic
polynomials extends boundedly as
\[
                    \J:H^1(\D)\longrightarrow L\log L(\T),\qquad \J f=(f\circ\alpha)^*.
\]
Equivalently, there is a constant $M_\alpha$ such that
\[
 \|(f\circ\alpha)^*\|_{L\log L(\T)}
 \leq M_\alpha\|f\|_{H^1},
 \qquad f\in\mathcal P.
\]
The operator norms in this characterization are equivalent to the
optimal BMOA testing constant in Theorem~\ref{thm:main}.
\end{theorem}

\begin{proof}
By Theorem~\ref{thm:main}, universal boundedness is equivalent to
boundedness of the composition map from $H^1$ into $X_{\BMOA}$.
Theorem~\ref{thm:X-is-LlogL} identifies this target with $L\log L$
with equivalent norms. This proves the assertion, including equivalence
of the corresponding operator norms. The extension from polynomials
follows by density and the continuous embedding $L\log L\hookrightarrow
L^1$. Its limit agrees with the usual $H^1$ composition by the
continuity of $C_\alpha$ on $H^1$.
\end{proof}

\begin{corollary}\label{cor:set}
For every measurable $E\subseteq\T$ of measure $s$,
\[
 \sup_{\|g\|_{\BMOA}\le1}\int_E |g^*|\,dm
 \asymp\|\ind_E\|_\Phi\asymp\omega(s).
\]
\end{corollary}
\begin{proof}
For $s>0$ the functional in Theorem~\ref{thm:X-is-LlogL} equals
$s\log(e+1/s)\asymp s\log(e/s)$ on $\ind_E$. For $s=0$ all terms
vanish. The upper estimate also follows directly from \eqref{eq:exp}
by Jensen's inequality on $E$, which gives
$\int_E |g^*|\,dm\le(s/a)\log(B/s)$.
\end{proof}
\section{Window estimates and normalized kernels}\label{sec:windows}
The key step is to use the same Carleson embedding theorem for a
whole family of weighted measures. The bounds must be uniform over
the dual unit ball.

\begin{lemma}\label{lem:car}
For a finite positive measure $\nu$ on $\overline\D$, the three
quantities
\[
 \sup_{\substack{p\in\Pcal\\\|p\|_{H^1}\le1}}\int|p|\,d\nu,\qquad
 \sup_{w\in\D}\int |F_w|\,d\nu,\qquad
 \sup_I\frac{\nu(S(I))}{|I|}
\]
are comparable with absolute constants.
\end{lemma}
\begin{proof}
Taylor polynomials approximate each $F_w$ uniformly on the closed
disc. Normalizing them proves that the first quantity dominates the
second. For an arc of length $h$ and centre $\xi$ put $w=(1-h)\xi$.
For $z=r\eta\in S(I)$ one has
\[
 |1-\bar wz|\le h+(1-r)+|\xi-\eta|\le(2+\pi)h,
 \qquad 1-|w|^2\ge h.
\]
Hence $|F_w|\ge (2+\pi)^{-2}/h$ on $S(I)$, proving the next comparison.

Let the third quantity be $M<\infty$. The restriction of $\nu$ to
$\T$ is dominated by $Mm$, first on arcs and then on Borel sets by
regularity. On $\D$ use the classical Carleson embedding theorem
\cite{Corona,Duren}. For a nonzero polynomial $p=JO$ in inner--outer
form let $u=\sqrt O$. Then $|p|\le|u|^2$ on $\D$ and
$\|u\|_2^2=\|p\|_{H^1}$, where the norm of $u$ is its Hardy norm.
Consequently
\[
 \int_\D |p|\,d\nu\le\int_\D |u|^2\,d\nu
 \lesssim M\|u\|_{H^2}^2=M\|p\|_{H^1}.
\]
Adding the boundary contribution gives the first bound.
\end{proof}

For a measurable $E\subseteq\T$ set
$\mu_E(A)=m(E\cap(\alpha^*)^{-1}(A))$ and define
\[
 N_E=\sup_{\substack{p\in\Pcal\\\|p\|_{H^1}\le1}}
       \|\ind_E p(\alpha^*)\|_\Phi.
\]
Allowing $E$ to vary will also give the essential norm estimate.

\begin{proposition}\label{prop:restricted}
Uniformly over measurable $E$ and analytic self-maps $\alpha$,
\begin{align*}
 N_E&\asymp
 \sup_{w\in\D}\sup_{\|g\|_{\BMOA}\le1}
 \int_E |F_w(\alpha^*)|\,|g^*|\,dm\\
 &\asymp\W(\mu_E).
\end{align*}
\end{proposition}
\begin{proof}
For each $g$ in the indicated unit ball define a positive measure
\[
 \nu_{E,g}(A)=\int_{E\cap(\alpha^*)^{-1}(A)} |g^*|\,dm.
\]
Write $\mathcal P_1$ for the polynomial unit ball in $H^1$ and
$\mathcal G$ for the dual unit ball. By Theorem~\ref{thm:X-is-LlogL}
and the definition of the pushforward,
\begin{align*}
 N_E&\asymp\sup_{p\in\mathcal P_1}\sup_{g\in\mathcal G}
       \int_E |p(\alpha^*)|\,|g^*|\,dm\\
 &=\sup_{g\in\mathcal G}\sup_{p\in\mathcal P_1}
       \int_{\overline\D}|p(z)|\,d\nu_{E,g}(z)\\
 &\asymp\sup_{g\in\mathcal G}\sup_{w\in\D}
       \int_{\overline\D}|F_w(z)|\,d\nu_{E,g}(z)
 \asymp\sup_{g\in\mathcal G}\sup_I\frac{\nu_{E,g}(S(I))}{|I|}.
\end{align*}
The last two comparisons use Lemma~\ref{lem:car}. The kernel
integral equals $\int_E|F_w(\alpha^*)|\,|g^*|\,dm$.
Fix an arc $I$ and set $A=E\cap(\alpha^*)^{-1}(S(I))$.
Corollary~\ref{cor:set} gives
\[
 \sup_{\|g\|_{\BMOA}\le1}\nu_{E,g}(S(I))
 =\sup_{\|g\|_{\BMOA}\le1}\int_A |g^*|\,dm
 \asymp\omega(m(A))=\omega(\mu_E(S(I))).
\]
The constants are independent of $E$, $I$ and $\alpha$.
Interchanging the suprema over $g$ and $I$ and dividing the
fixed-arc estimate by $|I|$ now gives $N_E\asymp\W(\mu_E)$.
\end{proof}

\begin{lemma}\label{lem:scale}
For a measure $\mu$ of mass at most one, $\W(\mu)<\infty$ if and
only if $\mu(S(I))\lesssim_\mu |I|/\log(e/|I|)$ for all $I$.
Either condition implies $\mu(\T)=0$.
\end{lemma}
\begin{proof}
Write $s=\mu(S(I))$, $h=|I|$, $L=\log(e/h)$. If $\W(\mu)\le M$
with $M\ge1$, then $s\le Mh$. For $L\ge 2\log M$ and $s>0$,
$\log(e/s)\ge L-\log M\ge L/2$, giving $s\le2Mh/L$.
The remaining arcs have length bounded below. Conversely suppose
$s\le Ch/L$ with $C\ge1$. For small $h$, monotonicity of $\omega$
on $[0,1]$ yields
\[
 \omega(s)\le\frac{Ch}{L}(L+\log L-\log C)\le2Ch.
\]
Again the remaining arcs cause no difficulty. Covering $\T$ by $n$
arcs of length $1/n$ gives $\mu(\T)\le C/\log(en)\to0$.
\end{proof}

\begin{proof}[Proof of Theorem~\ref{thm:summary}]
Theorem~\ref{thm:exact-LlogL} identifies (i) and (ii) with
$N_\T<\infty$ and gives $\U(\alpha)\asymp N_\T$. Apply
Proposition~\ref{prop:restricted} with $E=\T$, followed by
Lemma~\ref{lem:scale}. This proves (iii), (iv) and the two-sided
estimate \eqref{eq:quant} in both directions. The compactness assertion follows from
Theorems~\ref{thm:ess} and~\ref{thm:allcompact} below, whose
proofs use only the boundedness part proved here.
\end{proof}

\begin{corollary}
No self-map with $m\{|\alpha^*|=1\}>0$ has the universal-symbol
property. In particular, every inner map, including every disc
automorphism, fails the test.
\end{corollary}
\begin{proof}
The displayed mass equals $\mu_\alpha(\T)$. Apply Lemma~\ref{lem:scale}.
\end{proof}
\begin{example}
For $\alpha\equiv b\in\D$ put $d=1-|b|$. The smallest window
containing $b$ has length $d$, and $\mu_\alpha$ is a point mass.
Thus $\W(\mu_\alpha)=1/d$. In fact
\[
 \U(\alpha)=\frac1{1-|b|^2}.
\]
Indeed $\mathcal T_{\varphi,\alpha}f=f(b)P\varphi$ and
$\sup_{\|\varphi\|_\infty\le1}\|P\varphi\|_1=1$ by $L^2$
contractivity and $\varphi=1$. The point evaluation norm follows
by applying the $H^2$ estimate to the square root of the outer
factor, with equality for $F_b$. The best constant in
\eqref{eq:logwindow} is $\log(e/d)/d$. This explains the use of
$\omega$ in the quantitative estimate.
\end{example}
\subsection{Relation to Hardy--Orlicz embeddings}\label{sec:prior}
Once $\mu_\alpha(\T)=0$, the radial limit of $f\circ\alpha$ equals
$f(\alpha^*)$ almost everywhere by continuity in $\D$. The
pushforward identity identifies its Luxemburg norm with
$\|f\|_{\Phi,\mu_\alpha}$. To compare with
\cite[Theorem 4.10]{LLQRP-HO}, take
\[
 \Psi_1(t)=t^2,\qquad \Psi_2(t)=\Phi(t^2).
\]
These functions are convex and superlinear. For any finite interior
measure $\mu$ one has
$\||u|^2\|_{\Phi,\mu}=\|u\|_{\Psi_2,\mu}^2$ by substitution in the
Luxemburg norm. Taking $f=u^2$ in one direction and $u=\sqrt O$
for $f=JO$ in the other gives
\[
 \|H^1\hookrightarrow L^\Phi(\mu)\|
 =\|H^2\hookrightarrow L^{\Psi_2}(\mu)\|^2 .
\]
The arrows denote restriction operators. The same identity holds
for each restriction of $\mu$ to $\{|z|>r\}$. For both operators,
compactness is equivalent to convergence of these restricted norms
to zero as $r\uparrow1$. Indeed, the interior truncations are compact
by Taylor approximation, and multiplication by the tail indicators
converges strongly to zero in both target spaces by doubling.
The finite-net argument in Theorem~\ref{thm:ess} below gives the details.

Let $\rho_\mu(h)=\sup_{|I|=h}\mu(S(I))$ and
$K_\mu(h)=\sup_{0<t\le h}\rho_\mu(t)/t$. Changing the fixed
aperture of a window affects only absolute constants by covering
and enlargement. The necessary estimate in the cited theorem uses
\[
 \frac1{\Psi_2(A\Psi_1^{-1}(1/h))}
 =\frac{h}{A^2\log(e+A^2/h)} .
\]
For fixed $A>0$ this has the order of $h/\log(e/h)$ as $h\downarrow0$.
Conversely, the latter window bound yields
$K_\mu(h)\le C/\log(e/h)$. Choosing $0<A\le1$ sufficiently small gives
\[
 K_\mu(h)\le\frac1{A^2\log(e+A^2/h)},
\]
which is the sufficient envelope bound. Thus the earlier theorem
already yields the embedding criterion after factorization.
Likewise, $\rho_\mu(h)=o(h/\log(e/h))$ gives
$K_\mu(h)=o(1/\log(e/h))$, so the envelope estimate holds near zero
for every $A>0$. Conversely, the necessary window estimates for every
$A>0$ imply the little-$o$ bound by letting $A\to\infty$
\cite[Theorem 4.11]{LLQRP-HO}.
Proposition~\ref{prop:restricted} supplies the direct comparison
with weighted tests for the projected operators.
\section{Essential norms and universal compactness}\label{sec:compact}
Assume the boundedness conditions \textup{(i)--(iv)} of
Theorem~\ref{thm:summary}. For a bounded operator $A:X\to Y$ between
Banach spaces, its essential norm is
\[
 \|A\|_e=\inf\{\|A-K\|:K:X\to Y\text{ is compact and linear}\}.
\]
In particular, $\|A\|_e=0$ exactly when $A$ is compact.
The role of pullback measures in compact composition embeddings
is discussed in \cite{LLQRP,LLQRP-HO}. Here we first localize
$J_\alpha$ near the unit circle and then show how to detect the
resulting essential norm with a single Toeplitz symbol.

For $0<\delta\le1$ put
\[
 D_\delta(\alpha)=\sup_{0<|I|\le\delta}
 \frac{\omega(\mu_\alpha(S(I)))}{|I|},\qquad
 D(\alpha)=\lim_{\delta\downarrow0}D_\delta(\alpha).
\]
The limit exists because the suprema decrease as $\delta$ decreases
and are bounded by $\W(\mu_\alpha)$.

\begin{theorem}\label{thm:ess}
The composition embedding $\J:H^1\to\LL(m)$ satisfies
\begin{equation}\label{eq:ess}
 \|\J\|_e\asymp D(\alpha)
 =\lim_{\delta\downarrow0}\sup_{0<|I|\le\delta}
 \frac{\mu_\alpha(S(I))}{|I|}\log\frac{e}{|I|}.
\end{equation}
In particular, $\J$ is compact if and only if
\begin{equation}\label{eq:little}
 \lim_{\delta\downarrow0}\sup_{0<|I|\le\delta}
 \frac{\mu_\alpha(S(I))}{|I|}\log\frac{e}{|I|}=0 .
\end{equation}
\end{theorem}
\begin{proof}
For $0<r<1$ put $E_r=\{\zeta\in\T:|\alpha^*(\zeta)|>r\}$ and
$Q_r v=\ind_{E_r}v$. By Lemma~\ref{lem:scale},
$m(E_r)\downarrow\mu_\alpha(\T)=0$ as $r\uparrow1$.
Thus $\J f=f(\alpha^*)$ almost everywhere. Monotonicity of the
Luxemburg norm gives $\|Q_r\|\le1$.

\smallskip
\noindent\emph{Localization of the essential norm.}
Fix $v\in\LL(m)$ and $\varepsilon>0$. Choose $\lambda>0$ with
$\int_\T\Phi(|v|/\lambda)\,dm\le1$ and $k\ge0$ an integer with
$2^k\varepsilon\ge\lambda$. Since $\Phi(2t)\le4\Phi(t)$,
\[
 \int_\T\Phi(|v|/\varepsilon)\,dm
 \le4^k\int_\T\Phi(|v|/\lambda)\,dm<\infty.
\]
Absolute continuity of the integral gives
$\int_{E_r}\Phi(|v|/\varepsilon)\,dm\to0$. Once this integral is
at most one, $\|Q_rv\|_\Phi\le\varepsilon$. Thus $Q_rv\to0$ in
$\LL(m)$.

For compact $K:H^1\to\LL(m)$ take a finite $\varepsilon$-net
$v_1,\ldots,v_N$ for the image of the unit ball under $K$.
For each $\|f\|_{H^1}\le1$ choose $k$ with
$\|Kf-v_k\|_\Phi\le\varepsilon$. Then
\[
 \|Q_rKf\|_\Phi\le\|Kf-v_k\|_\Phi+\|Q_rv_k\|_\Phi
 \le\varepsilon+\max_{1\le j\le N}\|Q_rv_j\|_\Phi .
\]
Taking the supremum over $f$ and letting $r\uparrow1$ gives
$\limsup_{r\uparrow1}\|Q_rK\|\le\varepsilon$. Hence $\|Q_rK\|\to0$.
Since $\|Q_r\J\|$ decreases with $r$,
\[
 \lim_{r\uparrow1}\|Q_r\J\|
 \le\lim_{r\uparrow1}\bigl(\|\J-K\|+\|Q_rK\|\bigr)=\|\J-K\|.
\]
Taking the infimum over $K$ gives the lower bound for $\|\J\|_e$.

For the reverse estimate put $B_r=(\mathrm{Id}-Q_r)\J$.
For $f(z)=\sum_{k\ge0}a_kz^k$ define
\[
 B_{r,n}f=\ind_{\T\setminus E_r}\sum_{k=0}^n a_k(\alpha^*)^k.
\]
Each $B_{r,n}$ has rank at most $n+1$. Since
$|a_k|\le\|f\|_{H^1}$, for fixed $r<1$ we have
\[
 \|(B_r-B_{r,n})f\|_\Phi
 \le\|1\|_\Phi\|f\|_{H^1}\sum_{k>n}r^k
 =\|1\|_\Phi\|f\|_{H^1}\frac{r^{n+1}}{1-r}.
\]
Thus $B_r$ is compact and $\|\J\|_e\le\|\J-B_r\|=\|Q_r\J\|$.
Together with the preceding inequality this yields
\begin{equation}\label{eq:tail}
 \|\J\|_e=\lim_{r\uparrow1}\|Q_r\J\|
 \asymp\lim_{r\uparrow1}\W(\mu_{E_r})
\end{equation}
since polynomial density gives $\|Q_r\J\|=N_{E_r}$ and the constants
in Proposition~\ref{prop:restricted} are uniform in $r$.

\smallskip
\noindent\emph{Passage to small windows.}
For each Borel set $A\subseteq\overline\D$,
$\mu_{E_r}(A)=\mu_\alpha(A\cap\{|z|>r\})$.
If $|I|<1-r$, then $S(I)\subset\{|z|>r\}$, so
$\mu_{E_r}(S(I))=\mu_\alpha(S(I))$. For the upper bound split
the arcs at length $\delta$. Since $\mu_{E_r}\le\mu_\alpha$,
$\mu_{E_r}(\overline\D)=m(E_r)$ and $\omega$ is increasing,
\[
 D(\alpha)\le\W(\mu_{E_r})\le
 \max\left\{D_\delta(\alpha),\frac{\omega(m(E_r))}{\delta}\right\}.
\]
Letting $r\uparrow1$ and then $\delta\downarrow0$ proves that
$\lim_{r\uparrow1}\W(\mu_{E_r})=D(\alpha)$.

\smallskip
\noindent\emph{Comparison of the logarithmic factors.}
Put $s=\mu_\alpha(S(I))$, $h=|I|$ and $x=s/h$. Then
\[
 \frac{\omega(s)}h-\frac{s}{h}\log(e/h)
 =x\log(1/x),
\]
where the right side is zero at $x=0$ by continuity.
By \eqref{eq:logwindow}, when $h\le\delta$ we have
$x\le u_\delta:=C/\log(e/\delta)$. For small $\delta$,
$u_\delta<1/e$ and $x\log(1/x)$ is increasing on $[0,u_\delta]$.
Thus
\[
 0\le D_\delta(\alpha)-
 \sup_{0<|I|\le\delta}\frac{\mu_\alpha(S(I))}{|I|}
       \log\frac{e}{|I|}
 \le u_\delta\log(1/u_\delta)\longrightarrow0.
\]
This proves the equality of the two limits in \eqref{eq:ess}.
The compactness criterion follows by norm closedness of the
compact operators.
\end{proof}

\begin{corollary}\label{cor:uniform}
Put $B_r f=\ind_{\{|\alpha^*|\le r\}}\J f$. For $\varphi\in L^\infty(\T)$, let $M_\varphi$ denote multiplication
by $\varphi$. Then
\[
 \mathcal T_{\varphi,\alpha}=PM_\varphi\J,\qquad
 \|\mathcal T_{\varphi,\alpha}\|_e
 \lesssim\|\varphi\|_\infty\|\J\|_e.
\]
If \eqref{eq:little} holds, every $\mathcal T_{\varphi,\alpha}$ is
compact and
\[
 \lim_{r\uparrow1}\sup_{\|\varphi\|_\infty\le1}
 \|\mathcal T_{\varphi,\alpha}-PM_\varphi B_r\|_{H^1\to H^1}=0 .
\]
\end{corollary}
\begin{proof}
For $u\in L^2$, orthogonality, duality and
Theorem~\ref{thm:X-is-LlogL} give
\[
 \|Pu\|_{H^1}
 =\sup_{\|g\|_{\BMOA}\le1}\left|\int_\T u\overline{g^*}\,dm\right|
 \le\|u\|_{X_{\BMOA}}\lesssim\|u\|_\Phi .
\]
Here $L^2\subset\LL(m)$ since $\Phi(t)\le t+t^2$.
The doubling argument above applied to $\{|u|>n\}$ shows that
bounded truncations converge in $\LL(m)$. Thus $P$ extends
boundedly to $\LL(m)$ with values in $H^1$. Since
$\|M_\varphi v\|_\Phi\le\|\varphi\|_\infty\|v\|_\Phi$,
the factorization follows by agreement on polynomials and density.
For compact $K:H^1\to\LL(m)$, the operator $PM_\varphi K$ is compact
and
\[
 \|\mathcal T_{\varphi,\alpha}-PM_\varphi K\|
 \le\|P\|_{\LL(m)\to H^1}\|\varphi\|_\infty\|\J-K\|.
\]
Take the infimum over $K$ for the essential norm estimate. Taking
$K=B_r$ and using \eqref{eq:tail} gives the last assertion.
\end{proof}

\subsection{Noncompactness}
The phase in Lemma~\ref{lem:testing} may depend on both test
functions. To estimate an essential norm from below we must keep
one symbol fixed along an entire sequence. We can do this even
with the restriction $|\varphi|=1$ almost everywhere.

\begin{theorem}\label{thm:allcompact}
Under the hypotheses of Theorem~\ref{thm:ess},
\[
 \sup_{|\varphi|=1\ {\rm a.e.}}\|\mathcal T_{\varphi,\alpha}\|_e
 =\sup_{\|\varphi\|_\infty\le1}\|\mathcal T_{\varphi,\alpha}\|_e
 \asymp\|\J\|_e\asymp D(\alpha).
\]
More precisely, there is an absolute constant $c_0>0$ such that
for each such $\alpha$ there exists a measurable symbol $\varphi_\alpha$
with $|\varphi_\alpha|=1$ almost everywhere and
\[
 \|\mathcal T_{\varphi_\alpha,\alpha}\|_e\ge c_0D(\alpha).
\]
This lower bound does not require the supremum to be attained.
Thus compactness for every unimodular symbol, compactness for every
bounded symbol and the vanishing condition \eqref{eq:little} are
equivalent.
\end{theorem}
\begin{proof}
First fix $\|\varphi\|_\infty\le1$. Set $u=\varphi/|\varphi|$
on $\{\varphi\ne0\}$ and $u=1$ elsewhere. The functions
\[
 \varphi_\pm=u\bigl(|\varphi|\pm i\sqrt{1-|\varphi|^2}\bigr)
\]
are measurable, $|\varphi_\pm|=1$ almost everywhere and
$\varphi=(\varphi_++\varphi_-)/2$. Linearity in the symbol and
the triangle inequality for the essential norm give
\[
 \|\mathcal T_{\varphi,\alpha}\|_e
 \le\tfrac12\bigl(\|\mathcal T_{\varphi_+,\alpha}\|_e+
                   \|\mathcal T_{\varphi_-,\alpha}\|_e\bigr)
 \le\sup_{|\psi|=1\ {\rm a.e.}}\|\mathcal T_{\psi,\alpha}\|_e.
\]
The opposite inequality between the suprema follows by inclusion.

Corollary~\ref{cor:uniform} gives the upper bound and settles the
case $D(\alpha)=0$, for which we may take $\varphi_\alpha=1$.
Suppose $D=D(\alpha)>0$. Choose arcs $I_j$
with lengths $h_j\to0$ such that, writing
$A_j=(\alpha^*)^{-1}(S(I_j))$ and $s_j=m(A_j)$, we have
\[
 \omega(s_j)\ge Dh_j/2 .
\]
Then $s_j>0$ and $s_j\to0$ by \eqref{eq:logwindow}.
With $\xi_j$ the midpoint of $I_j$, let $p_j=F_{(1-h_j)\xi_j}$.
Lemma~\ref{lem:car} gives $|p_j(\alpha^*)|\gtrsim1/h_j$ on $A_j$.

\smallskip
\noindent\emph{Construction of weak-star null dual vectors.}
Define the analytic functions
\[
 H_j(z)=\int_{A_j}\frac{\xi+z}{\xi-z}\,dm(\xi),\qquad
 g_j(z)=\log(1+s_j^{-1/2}H_j(z)).
\]
Since $\operatorname{Re}H_j$ is the Poisson integral of
$\ind_{A_j}$, the principal logarithm is well defined. We have
\[
 \operatorname{Re}g_j\ge0,\qquad
 |\operatorname{Im}g_j|\le\pi/2,\qquad
 g_j(0)=\log(1+\sqrt{s_j})\to0 .
\]
The real part of $g_j$ is, up to sign and an additive constant,
the harmonic conjugate of its bounded imaginary part.
The boundedness of conjugation from $L^\infty$ into BMO
\cite{Garnett} therefore gives
$\|g_j\|_{\BMOA}\le C_0$ uniformly. Moreover, on $A_j$ the radial
limit of $\operatorname{Re}H_j$ equals one almost everywhere.
Using $|1+w|\ge1+\operatorname{Re}w$ for $\operatorname{Re}w\ge0$,
we get
\[
 |g_j^*|\ge\operatorname{Re}g_j^*
 \ge\log(1+s_j^{-1/2})\ge\tfrac12\log(1/s_j)
 \quad\text{a.e. on }A_j .
\]
For fixed $0<R<1$,
\[
 \sup_{|z|\le R}s_j^{-1/2}|H_j(z)|
 \le\frac{1+R}{1-R}\sqrt{s_j}\longrightarrow0 .
\]
It follows that $g_j\to0$ locally uniformly, so each fixed Taylor
coefficient tends to zero. For a polynomial $p$ this implies
$\langle p,g_j\rangle\to0$. For $F\in H^1$,
\[
 \limsup_j|\langle F,g_j\rangle|\le C_0\|F-p\|_{H^1}.
\]
Polynomial density proves weak-star convergence to zero.

\smallskip
\noindent\emph{Disjoint sets carrying the lower bounds.}
Set $q_j=p_j(\alpha^*)\overline{g_j^*}\in L^1$. Discarding
finitely many indices, we may assume $s_j\le e^{-1}$. Hence
$\log(1/s_j)\ge\tfrac12\log(e/s_j)$, and the kernel estimate gives
\[
 \int_{A_j}|q_j|\,dm
 \ge\frac{s_j\log(1/s_j)}{2(2+\pi)^2h_j}
 \ge\frac{\omega(s_j)}{4(2+\pi)^2h_j}
 \ge\frac{D}{8(2+\pi)^2}=:4\eta .
\]
Pass to a subsequence, relabelled in order, such that
\[
 \int_{A_k}|q_j|\,dm\le 2^{-k}\eta\qquad(j<k).
\]
At step $k$ this requires only finitely many absolute continuity
estimates, and the original measures $s_j$ tend to zero.
The sets $B_j=A_j\setminus\bigcup_{k>j}A_k$ are pairwise disjoint.
The mass lost in this step satisfies
\[
 \int_{A_j\setminus B_j}|q_j|\,dm
 \le\sum_{k>j}\int_{A_k}|q_j|\,dm
 \le\eta\sum_{k>j}2^{-k}=2^{-j}\eta .
\]
Hence $\int_{B_j}|q_j|\,dm\ge3\eta$.

\smallskip
\noindent\emph{Choice of one unimodular symbol.}
Put $B_0=\T\setminus\bigcup_{j\ge1}B_j$ and set $\varphi=1$ there.
Having defined $\varphi$ on $B_0,\ldots,B_{j-1}$, put
\[
 z_j=\sum_{k=0}^{j-1}\int_{B_k}\varphi q_j\,dm,\qquad
 \lambda_j=\begin{cases}z_j/|z_j|,&z_j\ne0,\\1,&z_j=0.\end{cases}
\]
On $B_j$ take $\varphi=\lambda_j\overline{q_j}/|q_j|$ where
$q_j\ne0$ and $\varphi=1$ elsewhere. The resulting function
is measurable and unimodular. In particular, the integral over
$B_j$ has phase $\lambda_j$ and cannot cancel the earlier contribution.
Writing $R_j=\sum_{k>j}\int_{B_k}\varphi q_j\,dm$, we have
$|R_j|\le2^{-j}\eta$. Since $z_j=\lambda_j|z_j|$,
\begin{align*}
 |\langle\mathcal T_{\varphi,\alpha}p_j,g_j\rangle|
 &=\left|\int_\T\varphi q_j\,dm\right|\\
 &=\left|\lambda_j\left(|z_j|+\int_{B_j}|q_j|\,dm\right)+R_j\right|\\
 &\ge |z_j|+3\eta-2^{-j}\eta\ge2\eta .
\end{align*}
The first equality follows from the factorization in
Corollary~\ref{cor:uniform} and orthogonality, since each
$p_j(\alpha^*)$ is bounded.

For any compact $K:H^1\to H^1$, the weak-star null sequence $g_j$
converges uniformly to zero on the closure of $\{Kp_j:j\ge1\}$,
by the finite-net argument. Since $\|p_j\|_{H^1}=1$,
\[
 C_0\|\mathcal T_{\varphi,\alpha}-K\|
 \ge |\langle(\mathcal T_{\varphi,\alpha}-K)p_j,g_j\rangle|
 \ge 2\eta-|\langle Kp_j,g_j\rangle|.
\]
Letting $j\to\infty$ and taking the infimum over $K$ gives
\[
 \|\mathcal T_{\varphi,\alpha}\|_e\ge 2\eta/C_0
 =\frac{D}{16(2+\pi)^2 C_0}.
\]
Taking $\varphi_\alpha=\varphi$ and $c_0=1/(16(2+\pi)^2 C_0)$
proves the asserted lower bound.
\end{proof}

\section{Sufficient conditions and boundary contact}\label{sec:examples}
\begin{theorem}\label{thm:H1H2}
Suppose $C_\alpha:H^1\to H^2$ is bounded with norm $K_\alpha$.
Then for every $\varphi\in L^\infty(\T)$,
\begin{equation}\label{eq:normestimate}
 \|\mathcal T_{\varphi,\alpha}\|_{H^1\to H^1}
 \le K_\alpha\|\varphi\|_\infty .
\end{equation}
\end{theorem}
\begin{proof}
For $p\in\Pcal$, contractivity of $P$ on $L^2$ gives
\[
 \|\mathcal T_{\varphi,\alpha}p\|_{H^1}
 \le\|P(\varphi J_\alpha p)\|_{H^2}
 \le\|\varphi\|_\infty\|C_\alpha p\|_{H^2}
 \le K_\alpha\|\varphi\|_\infty\|p\|_{H^1}.
\]
The assertion follows by polynomial density.
\end{proof}

\begin{proposition}\label{prop:carleson}
The map $C_\alpha:H^1\to H^2$ is bounded if and only if
\begin{equation}\label{eq:2carleson}
 A_\alpha:=\sup_{I\subseteq\T}
 \frac{\mu_\alpha(S(I))}{|I|^2}<\infty .
\end{equation}
In this case $K_\alpha^2\asymp A_\alpha$ and every
$\mathcal T_{\varphi,\alpha}$ with $\varphi\in L^\infty$ is compact
on $H^1$.
\end{proposition}
\begin{proof}
For $p\in\Pcal$, the pushforward formula gives
\[
 \|C_\alpha p\|_{H^2}^2
 =\int_\T|p(\alpha^*)|^2\,dm
 =\int_{\overline\D}|p(z)|^2\,d\mu_\alpha(z).
\]
For $h=|I|$ take $w=(1-h)\xi$ with $\xi$ the midpoint of $I$.
The formula holds for $F_w$ by uniform approximation. Thus if
$C_\alpha$ is bounded, Lemma~\ref{lem:car} and its kernel estimate give
\[
 K_\alpha^2\ge\|C_\alpha F_w\|_{H^2}^2
 \ge\int_{S(I)}|F_w|^2\,d\mu_\alpha
 \ge\frac{\mu_\alpha(S(I))}{(2+\pi)^4h^2}.
\]
Conversely, covering $\T$ by $n$ equal arcs gives
$\mu_\alpha(\T)\le nA_\alpha/n^2\to0$.
Duren's embedding theorem \cite{DurenExtension} with $p=1$, $q=2$,
applied to $\mu_\alpha/A_\alpha$, now yields
\[
 \|C_\alpha p\|_{H^2}^2\lesssim A_\alpha\|p\|_{H^1}^2.
\]
The extension agrees with composition by local uniform convergence.
Finally, for $0<h=|I|\le\delta\le1$,
\[
 \frac{\mu_\alpha(S(I))}{h}\log(e/h)
 \le A_\alpha h\log(e/h)\le A_\alpha\delta\log(e/\delta)\to0 .
\]
Apply Theorem~\ref{thm:allcompact}. The compactness conclusion
concerns the projected family on $H^1$.
\end{proof}

\begin{proposition}\label{prop:strict}
If $r=\|\alpha\|_\infty<1$, then
\[
 \|C_\alpha\|_{H^1\to H^\infty}=\frac1{1-r^2},
 \qquad
 \|\mathcal T_{\varphi,\alpha}\|_{H^1\to H^1}
 \le\frac{\|\varphi\|_\infty}{1-r^2}.
\]
Every such projected operator is compact on $H^1$.
\end{proposition}
\begin{proof}
For $w\in\D$, the evaluation functional $\delta_w(f)=f(w)$ has
norm $(1-|w|^2)^{-1}$ on $H^1$. Indeed, for $f=JO$ the $H^2$
evaluation estimate applied to $\sqrt O$ gives
$|f(w)|\le\|f\|_{H^1}/(1-|w|^2)$, with equality for $F_w$.
Interchanging the two suprema yields
\[
 \|C_\alpha\|_{H^1\to H^\infty}
 =\sup_{z\in\D}\sup_{\|f\|_{H^1}\le1}|f(\alpha(z))|
 =\sup_{z\in\D}\frac1{1-|\alpha(z)|^2}=\frac1{1-r^2}.
\]
Theorem~\ref{thm:H1H2} gives the stated inequality.
For $|I|<1-r$, $\mu_\alpha(S(I))=0$, so compactness follows
from \eqref{eq:little}.
\end{proof}

\begin{example}
For $\alpha(z)=az$ with $0<r=|a|<1$, the measure $\mu_\alpha$
is uniform on $|z|=r$. Hence for $h=|I|$,
\[
 \mu_\alpha(S(I))=
 \begin{cases}0,&h<1-r,\\ h,&h\ge1-r.\end{cases}
\]
Consequently
\[
 A_\alpha=\frac1{1-r},\qquad
 \W(\mu_\alpha)=\sup_{1-r\le h\le1}\log(e/h)
 =\log\frac{e}{1-r}.
\]
Thus $\U(\alpha)\asymp\log(e/(1-r))$ by \eqref{eq:quant},
whereas the $H^2$ embedding gives an upper bound of order
$(1-r)^{-1/2}$. For $a=0$ the operator is
$f\mapsto f(0)P\varphi$ and $\U(\alpha)=1$.
\end{example}

\begin{proposition}[Radial integrability]\label{prop:radial-suff}
Put $d(z)=1-|z|$ and let $\Phi(t)=t\log(e+t)$. If
\begin{equation}\label{eq:radial-sum}
 \int_{\overline{\D}}\frac{1}{d(z)}\log\!\left(e+\frac{1}{d(z)}\right)\,d\mu_\alpha(z)<\infty,
\end{equation}
where the integrand is interpreted as $+\infty$ on $\T$, then
$\J:H^1\to L\log L(\T)$ is compact.

The integral is finite precisely when $\mu_\alpha(\T)=0$ and
\begin{equation}\label{eq:dyadic-radial}
 \sum_{n\geq 1}2^n(n+1)\,
 \mu_\alpha\!\left(\left\{z:2^{-n-1}<1-|z|\leq2^{-n}\right\}\right)<\infty.
\end{equation}
\end{proposition}
\begin{proof}
For $\|f\|_{H^1}\le1$, point evaluation gives
$|f(z)|\le(1-|z|^2)^{-1}\le1/d(z)$. The hypothesis excludes boundary
mass. Since $\Phi(2t)\le4\Phi(t)$, the function
$\Phi(1/(\varepsilon d))$ is integrable for every $\varepsilon>0$.
The majorant $1/d$ therefore gives boundedness, and
\[
 \sup_{\|f\|_{H^1}\le1}\int_\T
 \Phi(|Q_r\J f|/\varepsilon)\,dm
 \le\int_{|z|>r}\Phi(1/(\varepsilon d(z)))\,d\mu_\alpha(z)\to0 .
\]
Thus $\|Q_r\J\|\to0$, proving compactness by \eqref{eq:tail}.
For $2^{-n-1}<d(z)\le2^{-n}$ the integrand in
\eqref{eq:radial-sum} is comparable to $2^n(n+1)$. The part
$d(z)>1/2$ contributes a finite amount. Boundary points lie in none
of the layers, and their contribution to the integral is infinite
if they have positive mass.
\end{proof}
\begin{remark}
For $\alpha(z)=z$ the series in \eqref{eq:dyadic-radial} is zero,
but $\mu_\alpha(\T)=1$. The boundary hypothesis is therefore
indispensable.
\end{remark}

\begin{corollary}\label{thm:finite-contact}
Suppose that on finitely many angular neighborhoods of $t_j$ one has
\[
 1-|\alpha^*(e^{it})|\ge c_j|t-t_j|^{\beta_j}
 \quad\text{a.e.},\qquad c_j>0,\quad 0<\beta_j<1 ,
\]
using circular distance. Suppose the left side is bounded below
by a positive constant almost everywhere off these neighborhoods.
Then $\J$ is compact and every $\mathcal T_{\varphi,\alpha}$ is compact.
\end{corollary}
\begin{proof}
The integral in \eqref{eq:radial-sum} is bounded near each $t_j$
by a constant times the integral of
$x^{-\beta_j}\log(e+x^{-\beta_j})$ near zero, which is finite.
Apply Proposition~\ref{prop:radial-suff} and Corollary~\ref{cor:uniform}.
\end{proof}

\begin{lemma}\label{lem:hardy-orlicz}
Let $0<\beta<1$ and $0<c<2^{1-\beta}$. Define
\begin{equation}\label{eq:fractional-alpha}
  \alpha_{\beta,c}(z)=1-c(1-z)^\beta,
  \qquad z\in\D,
\end{equation}
where the principal branch is used. Then $\alpha_{\beta,c}$ is an
analytic self-map of $\D$. Moreover, for every $f\in H^1$,
\begin{equation}\label{eq:orlicz-embedding}
  \|(f\circ\alpha_{\beta,c})^*\|_{L\log L(\T)}
  \leq C_{\beta,c}\|f\|_{H^1}.
\end{equation}
\end{lemma}

\begin{proof}
Put $1-z=\rho e^{i\theta}$. Since $z\in\D$, we have
$|\theta|<\pi/2$ and $\rho<2\cos\theta$. The concavity of
$\log\cos x$ on $(-\pi/2,\pi/2)$ gives
$\cos(\beta\theta)\geq(\cos\theta)^\beta$. Hence
\[
 c\rho^\beta< c2^\beta(\cos\theta)^\beta
 \leq c2^\beta\cos(\beta\theta)
 <2\cos(\beta\theta),
\]
where the last inequality follows from $c<2^{1-\beta}$. Therefore
\[
 |\alpha_{\beta,c}(z)|^2
 =1-2c\rho^\beta\cos(\beta\theta)+c^2\rho^{2\beta}<1,
\]
so $\alpha_{\beta,c}(\D)\subset\D$.

For $w\in\D$, the standard point-evaluation estimate for $H^1$ gives
$|f(w)|\leq C\|f\|_{H^1}/(1-|w|)$. For $t$ near zero,
\[
 1-|\alpha_{\beta,c}(e^{it})|
 =1-|1-c(1-e^{it})^\beta|
 \asymp |t|^\beta.
\]
Indeed, $\operatorname{Re}(1-e^{it})^\beta\asymp |t|^\beta$ and
$|1-e^{it}|^{2\beta}=O(|t|^{2\beta})$; away from $t=0$ the
boundary values of $\alpha_{\beta,c}$ stay strictly inside $\D$.
Consequently, after changing the constant,
\[
 |f(\alpha_{\beta,c}(e^{it}))|
 \leq C_{\beta,c}\|f\|_{H^1}|t|^{-\beta}
 \quad (0<|t|\leq\pi).
\]
Let $\Phi(s)=s\log(e+s)$, an Orlicz function defining $L\log L$.
Since $0<\beta<1$,
the function $|t|^{-\beta}\log(e+|t|^{-\beta})$ is integrable near
zero. This gives \eqref{eq:orlicz-embedding} by the Luxemburg norm
definition. The same boundary estimate verifies the hypotheses of
Corollary~\ref{thm:finite-contact}.
\end{proof}

\begin{proposition}\label{thm:counterexample}
For the maps of Lemma~\ref{lem:hardy-orlicz}, $\J$ is compact and
\[
 C_{\alpha_{\beta,c}}:H^1\to H^2\text{ is bounded}
 \quad\Longleftrightarrow\quad \beta\le\tfrac12 .
\]
Every $\mathcal T_{\varphi,\alpha}$ with $\varphi\in L^\infty$ is compact on $H^1$. As a map into $H^2$, composition is compact exactly for $\beta<1/2$.
In particular $\alpha(z)=1-\tfrac12(1-z)^{3/4}$ has the
universal-symbol property and fails the quadratic window test.
\end{proposition}
\begin{proof}
Compactness of $\J$ and the projected operators follows from Corollary~\ref{thm:finite-contact}. Write $\alpha$
for $\alpha_{\beta,c}$. If $\alpha(e^{it})\in S(I)$ with $|I|=h$
small, the estimate $1-|\alpha(e^{it})|\asymp|t|^\beta$ forces
$|t|\lesssim h^{1/\beta}$. Conversely, for a window of length $h$
centred at $1$, all $|t|\le c_0h^{1/\beta}$ are admitted for a
sufficiently small fixed $c_0$, since
$|1-\alpha(e^{it})|\le c|t|^\beta$. In fact $|1-z|\le h/4$ implies
$1-|z|\le h$ and $|\arg z|\le\pi h$ for small $h$. Thus
\[
 \sup_{|I|=h}\mu_\alpha(S(I))\asymp h^{1/\beta}.
\]
Proposition~\ref{prop:carleson} gives the boundedness criterion.
For $\beta<1/2$, the pointwise majorant $C|t|^{-\beta}$ for the
composed unit ball lies in $L^2$. Montel's theorem gives a locally
uniformly convergent subsequence from any bounded sequence in $H^1$.
Since $|\alpha^*|<1$ almost everywhere, dominated convergence gives
convergence of its compositions in $H^2$. At $\beta=1/2$ the functions
$F_{1-h}\circ\alpha$ tend to zero locally uniformly, yet their squared
$H^2$ norms are bounded below by a positive constant by the centred
window estimate. Hence no subsequence with $h\downarrow0$ converges in
$H^2$. For $\beta=3/4$ the maximal window mass is comparable to
$h^{4/3}$. Testing on the kernel $F_{1-h}$ gives
$\|F_{1-h}\circ\alpha\|_{H^2}^2\gtrsim h^{-2/3}$.
\end{proof}
\begin{proposition}
\label{prop:poisson-sufficient}
Assume that $|\alpha^*(\zeta)|<1$ for almost every $\zeta\in\T$.
Suppose
\begin{equation}\label{eq:poisson-sufficient}
 \sup_{\xi\in\T}\sup_{\|g\|_{\BMOA}\leq1}
 \int_{\T}
 \frac{1-|\alpha^*(\zeta)|^2}
 {|\xi-\alpha^*(\zeta)|^2}
 |g^*(\zeta)|\,dm(\zeta)<\infty.
\end{equation}
Then the full BMOA testing condition \eqref{eq:BMOAcriterion} holds.
\end{proposition}

\begin{proof}
Let $f\in H^1$. For almost every $\zeta$, the subharmonic
Poisson majorization gives
\[
 |f(\alpha^*(\zeta))|
 \leq \int_{\T}P_{\alpha^*(\zeta)}(\xi)
                  |f^*(\xi)|\,dm(\xi),
 \qquad
 P_z(\xi)=\frac{1-|z|^2}{|\xi-z|^2}.
\]
For $g\in\BMOA$, multiply by $|g^*(\zeta)|$, integrate in $\zeta$,
and apply Tonelli's theorem. The result is
\[
\begin{split}
 \int_{\T}|f(\alpha^*)||g^*|\,dm
 &\leq \int_{\T}|f^*(\xi)|
       \left(\int_{\T}P_{\alpha^*(\zeta)}(\xi)
                    |g^*(\zeta)|\,dm(\zeta)\right)dm(\xi)\\
 &\leq C\|f\|_{H^1}\|g\|_{\BMOA},
\end{split}
\]
where $C$ is the supremum in (\ref{eq:poisson-sufficient}). This is
(\ref{eq:BMOAcriterion}).
\end{proof}
\section{A logarithmic example}\label{sec:critical}

The fractional power maps considered in the preceding section
induce compact embeddings into $L\log L$. We now introduce a family of analytic
self-maps that illustrates the sharpness of the logarithmic
condition \eqref{eq:logwindow} and distinguishes boundedness
from compactness.

\begin{theorem}\label{thm:logfamily}
Fix $\gamma>0$ and $A>2\gamma+3$. For all sufficiently small
$c>0$, the principal branches in
\[
 \alpha_\gamma(z)=1-c(1-z)
 \left(A+\log\frac1{1-z}\right)^\gamma
\]
define an analytic self-map with $\|\alpha_\gamma\|_\infty=1$.
Its window function satisfies
\begin{equation}\label{eq:logrho}
 \sup_{|I|=h}\mu_{\alpha_\gamma}(S(I))
 \sim \frac{h}{c(\log(e/h))^\gamma}\qquad(h\downarrow0).
\end{equation}
Consequently the universal-symbol property holds precisely when
$\gamma\ge1$. At $\gamma=1$ the embedding $J_{\alpha_1}$ is
bounded and noncompact, with
\[
 D(\alpha_1)=\frac1c,\qquad \|J_{\alpha_1}\|_e\asymp\frac1c .
\]
For $\gamma>1$ the embedding $J_{\alpha_\gamma}$ is compact.
\end{theorem}

\begin{proof}
Put $u=1-z=\rho e^{i\theta}$, $L=A-\log\rho$ and
$H(u)=u(A-\log u)^\gamma$. For $z\in\overline\D\setminus\{1\}$
we have $|\theta|\le\pi/2$, $L\ge A-\log2$ and
\[
 |H(u)|\asymp\rho L^\gamma,\qquad
 \arg H(u)=\theta-\gamma\arctan(\theta/L).
\]
The angle on the right has the sign of $\theta$ and absolute value
at most $|\theta|$. When $|\theta|\ge\pi/4$ the reduction in its
absolute value is at least a positive constant times $1/L$.
For smaller angles its cosine is bounded below by $1/\sqrt2$.
Hence $\cos(\arg H(u))\gtrsim1/L$ and
\[
 \frac{|H(u)|^2}{\operatorname{Re} H(u)}
 \lesssim \rho L^{\gamma+1}.
\]
The last expression is bounded on $0<\rho\le2$ and tends to zero
at zero. Choose $c$ so that $c|H|^2\le\operatorname{Re} H$
throughout this region of $u=1-z$. Then
\[
 1-|1-cH|^2=2c\operatorname{Re}H-c^2|H|^2
 \ge c\operatorname{Re}H>0 .
\]
The map extends continuously to $1$ with value $1$ and has no other
boundary contact.

Let $b(t)=\alpha_\gamma(e^{it})$ and $\ell(t)=\log(e/|t|)$ near
zero. Put $u=1-e^{it}$, with $\rho,\theta,L$ as above. Then
$\rho=2|\sin(t/2)|\sim |t|$, $L=\ell(t)+O(1)$ and
$|\theta|=\pi/2-|t|/2$. The angular deficit satisfies
\[
 \Delta(t)=\frac{\pi}{2}-|\arg H(u)|
 =\frac{|t|}{2}+\gamma\arctan\frac{|\theta|}{L}
 \sim\frac{\gamma\pi}{2\ell(t)},
\]
because $|t|\ell(t)\to0$ and $\arctan x\sim x$ at zero.
Now $|H(u)|\sim |t|\ell(t)^\gamma$ and
$\operatorname{Re}H(u)=|H(u)|\sin\Delta(t)$. In particular,
$|H(u)|^2/\operatorname{Re}H(u)=O(|t|\ell(t)^{\gamma+1})=o(1)$.
Rationalizing the radial distance gives
\[
 1-|b(t)|=\frac{2c\operatorname{Re}H(u)-c^2|H(u)|^2}{1+|b(t)|}
 \sim\frac{c\gamma\pi}{2}|t|\ell(t)^{\gamma-1}.
\]
Combining this with $|1-b(t)|=c|H(u)|$ yields
\begin{equation}\label{eq:twoorders}
 |1-b(t)|\asymp |t|\ell(t)^\gamma,\qquad
 1-|b(t)|\asymp |t|\ell(t)^{\gamma-1}.
\end{equation}
Write $\psi(t)=\arg b(t)$ continuously near zero with $\psi(0)=0$.
For $V=A-\log(1-e^{it})$ we have $V/\ell(t)\to1$ and
\[
 b'(t)=ci e^{it} V^\gamma(1-\gamma/V),\qquad
 \psi'(t)=\operatorname{Im}\frac{b'(t)}{b(t)}
 \sim c\ell(t)^\gamma .
\]
Thus $\psi$ increases on both sides of zero and, by continuity, across
zero. Since $(t\ell(t)^\gamma)'=\ell(t)^\gamma(1-\gamma/\ell(t))$,
l'H\^opital's rule gives $\psi(t)\sim ct\ell(t)^\gamma$.

Put $L_h=\log(e/h)$ and fix $0<\varepsilon<1$. By uniqueness of
contact, all preimages of windows of length $h$ lie near zero for
small $h$, with $-\pi<t\le\pi$. In fact $|t|\le h^{1-\varepsilon}$.
Indeed, $x\ell(x)^{\gamma-1}$ increases for small $x>0$, and its
value at $h^{1-\varepsilon}$ divided by $h$ tends to infinity,
contradicting $1-|b(t)|\le h$ in \eqref{eq:twoorders} for larger $|t|$.
Throughout this punctured interval,
\[
 \psi'(t)\ge (1-\varepsilon)c\,((1-\varepsilon)L_h)^\gamma.
\]
The arguments of two points in the same window differ by at most
$2\pi h$ in the local branch. The mean value theorem, applied on
each side of zero if necessary, bounds the diameter of the preimage.
Dividing by $2\pi$ to normalize length gives
\[
 \rho_{\mu_{\alpha_\gamma}}(h)
 \le\frac{h}{c(1-\varepsilon)^{\gamma+1}L_h^\gamma}.
\]
Conversely, take the arc centred at $1$ and put
$x_h=(1-\varepsilon)\pi h/(cL_h^\gamma)$. Since $\ell(x_h)\sim L_h$,
$|\psi(\pm x_h)|\sim(1-\varepsilon)\pi h$. By monotonicity,
$|\psi(t)|\le\pi h$ on $[-x_h,x_h]$ for small $h$. On this interval
\eqref{eq:twoorders} gives $1-|b(t)|=O(h/L_h)<h$. The window
therefore has mass at least $x_h/\pi$. Letting $\varepsilon\downarrow0$
proves \eqref{eq:logrho}. In particular,
\[
 \frac{L_h\rho_{\mu_{\alpha_\gamma}}(h)}{h}
 \sim \frac{L_h^{1-\gamma}}{c}.
\]
Theorem~\ref{thm:summary} gives the boundedness threshold.
At $\gamma=1$ the limit is $1/c$, while for $\gamma>1$ it is zero.
The claims about $D(\alpha_1)$, the essential norm and compactness
follow from \eqref{eq:ess}.
\end{proof}

\begin{corollary}\label{cor:two-symbols}
If $\J:H^1\to\LL(m)$ is bounded, then $C_\alpha:H^1\to H^1$
is compact. In particular, for the critical map $\alpha_1$ in
Theorem~\ref{thm:logfamily}, the operator
$\mathcal T_{1,\alpha_1}=C_{\alpha_1}$ is compact, whereas some
unimodular symbol $\varphi$ satisfies
$\|\mathcal T_{\varphi,\alpha_1}\|_e\ge c_0/c>0$, with $c_0$ as in
Theorem~\ref{thm:allcompact}.
\end{corollary}
\begin{proof}
Put $E_r=\{|\alpha^*|>r\}$ and $s_r=m(E_r)$. By
Lemma~\ref{lem:scale}, $s_r\to0$ as $r\uparrow1$. Write
$M=\|\J\|_{H^1\to\LL(m)}>0$. For $\|f\|_{H^1}\le1$ and $s_r>0$,
Jensen's inequality for the probability measure $\ind_{E_r}\,dm/s_r$
and the Luxemburg norm give
\[
 \Phi\left(\frac{1}{Ms_r}\int_{E_r}|\J f|\,dm\right)
 \le \frac1{s_r}\int_{E_r}\Phi(|\J f|/M)\,dm\le\frac1{s_r}.
\]
Consequently
\[
 \sup_{\|f\|_{H^1}\le1}\int_{E_r}|\J f|\,dm
 \le M s_r\Phi^{-1}(1/s_r)\longrightarrow0,
\]
since $\Phi(t)/t\to\infty$. If $s_r=0$, the integral is zero.
The interior truncations $B_r$ in Theorem~\ref{thm:ess} are compact
into $\LL(m)$ and hence into $L^1(m)$. They therefore converge in
operator norm to $\J$ as a map into $L^1(m)$. The boundary value map
identifies $H^1$ isometrically with a closed subspace of $L^1(m)$,
so compactness of this boundary map $f\mapsto(f\circ\alpha)^*$
implies compactness of $C_\alpha$ on $H^1$.
Finally, $\mathcal T_{1,\alpha}=C_\alpha$ by agreement on polynomials
and density. Apply Theorem~\ref{thm:allcompact} with $D(\alpha_1)=1/c$
to obtain the second symbol.
\end{proof}

\begin{corollary}\label{cor:radial-logfamily}
Condition \eqref{eq:radial-sum} holds for $\alpha_\gamma$ exactly when
$\gamma>3$. In particular it is unnecessary for compactness of
$J_{\alpha_\gamma}$ when $1<\gamma\le3$.
\end{corollary}
\begin{proof}
By \eqref{eq:twoorders}, $\log(e+1/d(b(t)))\sim\ell(t)$.
Away from zero the integrand is bounded. Its integral near zero is
comparable to
\[
 \int_0^\varepsilon\frac{dt}{t\ell(t)^{\gamma-2}}
 =\int_{\ell(\varepsilon)}^\infty u^{2-\gamma}\,du ,
\]
which converges precisely when $\gamma>3$.
\end{proof}

\begin{corollary}\label{cor:poisson-counterexample}
The Poisson condition in Proposition~\ref{prop:poisson-sufficient}
can fail for a map with the universal-symbol property.
\end{corollary}
\begin{proof}
Use $\gamma=1$ in Theorem~\ref{thm:logfamily} and $\xi=1$ in
\eqref{eq:poisson-sufficient}. The analytic function
$g(z)=\log(1/(1-z))$ belongs to $\BMOA$ since its imaginary part
is bounded and harmonic conjugation maps bounded boundary data into
BMO \cite{Garnett}. For $t$ near zero, $|g^*(e^{it})|\gtrsim\ell(t)$.
By \eqref{eq:twoorders} the integrand, before normalization of $g$,
satisfies
\[
 \frac{1-|b(t)|^2}{|1-b(t)|^2}|g^*(e^{it})|
 \gtrsim\frac{|t|\ell(t)}{|t|^2\ell(t)^2}
 =\frac1{|t|\ell(t)} .
\]
The last function has a divergent integral at zero, and dividing by
$\|g\|_{\BMOA}$ preserves divergence. Boundedness for every symbol
follows from \eqref{eq:logrho}.
\end{proof}

\section*{Declarations}
\noindent\textbf{Funding.}
The author received no funding or other support for the preparation of this manuscript.

\medskip
\noindent\textbf{Competing interests.}
The author declares no competing interests.

\medskip
\noindent\textbf{Data availability.}
NA

\end{document}